\documentclass[11pt,reqno]{amsart}
\usepackage{amsmath,amssymb}

\usepackage[a4paper,margin=30mm]{geometry}

\newtheorem{lemma}{Lemma}[section]
\newtheorem{proposition}[lemma]{Proposition}
\newtheorem{theorem}{Theorem}
\newtheorem{corollary}[theorem]{Corollary}
\theoremstyle{remark}

\DeclareMathOperator{\diam}{diam}
\DeclareMathOperator{\asrk}{asrk}

\newcommand{\R}{\mathbb R}
\newcommand{\Lens}{\mathcal L}

\begin{document}

\title[Linear fillings in Hadamard spaces]{Linear isoperimetric inequalities in
cocompact Hadamard spaces}
\author{Jonas W. Peteranderl}
\address[Jonas W.~Peteranderl]{CEREMADE, Universit\'e Paris Dauphine-PSL, Place de Lattre de Tassigny, 75016 Paris 16, France}
\email{peteranderl@ceremade.dauphine.fr}
\author{Stephan Stadler}
\address[Stephan Stadler]{Institut f\"ur Mathematik, Universit\"at Paderborn, Warburger Str.~100, 33098 Paderborn, Germany}
\email{sstadler@math.uni-paderborn.de}

\date{December 14, 2026}
\thanks{\copyright\ 2026 by the authors. This paper may be reproduced,
  in its entirety, for non-commercial purposes.}

\begin{abstract}
Integral $k$-cycles, $k\geq 1$, in a proper cocompact Hadamard space satisfy a linear isoperimetric inequality if and only if the space contains no $(k+1)$-flat. This confirms Gromov's conjecture on linear filling inequalities in this setting. As a further consequence of our construction, we prove that every CAT(0) group has Yu's Property~A and hence is exact.
\end{abstract}
\maketitle

\section{Introduction}

A \emph{Hadamard space} is a complete CAT(0) space. By a theorem of Wenger \cite{Wen05}, every integral $k$-cycle $T$ in a Hadamard space $X$, $k\geq 1$, bounds an integral $(k+1)$-current $V$ with
\[
 M(V)\leq c_k M(T)^{(k+1)/k}.
\]
Here and throughout the paper we use integral currents in the sense of Ambrosio and Kirchheim \cite{AK00}; $\mathbf I_k(X)$ denotes the space of integral $k$-currents in $X$ and $M$ denotes mass. A \emph{$j$-flat} is an isometrically embedded copy of $\R^j$. In the presence of a $(k+1)$-flat, the exponent is optimal, as can be seen by projecting fillings of Euclidean $k$-spheres onto the flat. In hyperbolic space, on the other hand, there is a linear bound. Gromov conjectured that for proper cocompact Hadamard spaces the transition between Euclidean and linear filling inequalities occurs precisely at the rank of the space \cite[\S 6.B$_2$, p.~128]{Gro93}.

The \emph{asymptotic rank} $\asrk(X)$ of a Hadamard space can be characterized as the supremum of the dimensions of Euclidean balls of positive radius occurring in asymptotic cones of $X$ \cite[Proposition 3.1]{Wen11}. Recall that a metric space is \emph{proper} if its closed bounded subsets are compact, and \emph{cocompact} if the translates of a compact subset under its isometry group cover the space. For proper cocompact Hadamard spaces, the asymptotic rank coincides with the \emph{flat rank}, the supremum of the dimensions of flats in $X$, by Kleiner \cite[Theorem C]{Kle99}.

\begin{theorem}\label{thm:linear-filling}
Let $X$ be a proper cocompact Hadamard space and let $k\geq 1$ be an integer. The following are equivalent:
\begin{enumerate}
 \item[(i)] $\asrk(X)\leq k$ (equivalently, $X$ contains no $(k+1)$-flat);
 \item[(ii)] there exists $C_k<\infty$ such that every integral $k$-cycle $T$ in $X$ bounds an integral $(k+1)$-current $V$ in $X$ with
 \[
   M(V)\leq C_k M(T).
 \]
\end{enumerate}
Under these conditions, if $T$ has compact support, then $V$ can be chosen with compact support.
\end{theorem}

Cocompactness cannot be dropped from the theorem in general: for each $k\geq 2$ there is a locally compact, geodesically complete Hadamard space of asymptotic rank $k$ in which the linear inequality fails for integral $k$-cycles \cite{Sta26}.

Gromov \cite[5.D(5)(b$\,\prime$)]{Gro93} already stated the corresponding filling bounds for symmetric spaces of noncompact type and proposed a proof using projection onto a maximal flat. Leuzinger \cite{Leu14} gave a proof of these bounds for Lipschitz chains and products of symmetric spaces of noncompact type, Euclidean spaces and Euclidean buildings. For homogeneous Hadamard manifolds, Isleifsson \cite{Isl25} proved the linear inequality for compactly supported integral cycles of dimension at least the flat rank. The case $k=1$ of Theorem~\ref{thm:linear-filling} is classical: a Hadamard space of asymptotic rank at most one is Gromov hyperbolic and admits a linear isoperimetric inequality for curves \cite{Wen08,Wen11}. Higher-dimensional linear inequalities in word-hyperbolic groups were proved by Lang \cite{Lan00}.

Wenger \cite[Theorem 1.2]{Wen11} proved that in a Hadamard space, if $k\geq\asrk(X)$, then the $(k+1)$-dimensional filling function satisfies
\[
 \operatorname{FV}_{k+1}^X(v)=o(v^{(k+1)/k})
 \qquad\text{as} \quad v\to\infty.
\]
Here $\operatorname{FV}_{k+1}^X(v)$ is the supremum of the infimal filling masses of integral $k$-cycles of mass at most $v$. For Gromov hyperbolic Hadamard spaces, Wenger also obtained bounds with exponent $1+\delta$ for every $\delta>0$ in cycle dimensions $k\geq 2$ \cite[Theorem 1.6]{Wen11}. Goldhirsch and Lang \cite{GL23} proved a linear filling inequality for compactly supported integral $k$-cycles of controlled upper density when $k\geq\asrk(X)$ in proper Hadamard spaces. Estimates with exponent arbitrarily close to one for null-homotopies of Lipschitz $2$-spheres in proper Hadamard spaces of asymptotic rank two were obtained by Dru\c{t}u, Lang, Papasoglu, and the second author \cite{DLPS25}. Lang, the second author, and Urech \cite{LSU26} proved the corresponding homological inequalities in dimensions $k\geq 2$ under the additional assumption of finite asymptotic Nagata dimension. More recently, the first author \cite{Pet26} showed that Wenger's sub-Euclidean inequality can be improved to a linear one in the presence of finite asymptotic Nagata dimension, in arbitrary finite asymptotic rank.

The construction of certain partitions of unity in the proof also answers the question of whether every CAT(0) group has Yu's Property A; see \cite[Introduction]{BCGO26}.

\begin{corollary}\label{cor:property-a}
Every CAT(0) group has Property A and hence is exact.
\end{corollary}

The approximation of integral currents by Lipschitz chains \cite[Corollary 1.3]{Sta26b} yields the following consequence of Theorem~\ref{thm:linear-filling}.

For a Lipschitz chain, $\operatorname{Vol}$ denotes the sum of the parametrized volumes of its simplices, counted with absolute multiplicities.

\begin{corollary}\label{cor:lipschitz-filling}
If $X$ is a proper cocompact Hadamard space  and $k\geq \max\{\asrk(X),1\}$, then every integral Lipschitz $k$-cycle $\beta$ in $X$ satisfies
\[
 \inf_{\alpha}\operatorname{Vol}(\alpha)
 \leq C_k\operatorname{Vol}(\beta),
\]where the infimum is taken over integral Lipschitz $(k+1)$-chains $\alpha$ with $\partial\alpha=\beta$.
\end{corollary}
For $k\geq 2$, the homotopical version of our result follows from Corollary~\ref{cor:lipschitz-filling} and a theorem of Vikman and Wenger \cite[Theorem 1.4]{VW26} on passing from chain fillings to Lipschitz extensions. The case $k=1$ is classical.

\begin{corollary}\label{cor:homotopical}
If $X$ is a proper cocompact Hadamard space  and $k\geq \max\{\asrk(X),1\}$, there exists $C<\infty$ such that every Lipschitz map $f\colon S^k\to X$ admits a Lipschitz extension $\bar f\colon D^{k+1}\to X$ with
\[
 \operatorname{Vol}(\bar f)\leq C\operatorname{Vol}(f).
\]
Here $S^k$ and $D^{k+1}$ are the unit sphere and ball, and $\operatorname{Vol}$ denotes parametrized volume.
\end{corollary}
By the same arguments, using \cite{Pet26}, both corollaries also hold for Hadamard spaces~$X$ of finite asymptotic Nagata dimension whenever $k\geq\max\{\asrk(X),1\}$.

\subsection{Strategy of proof}

We follow the absorption argument of the first author \cite{Pet26}. Given a cycle $T$ and a filling $V$, we seek a new filling of $T$ of mass at most $CM(T)+\theta M(V)$, where $\theta<1$ and both constants are independent of $T$ and $V$. The main difficulty is to obtain this estimate without assuming finite asymptotic Nagata dimension. 

The geometric part of our proof is motivated by the strainer theory of
Lytchak and Nagano \cite{LN19}. We consider a macroscopic analogue
of strainer fibers. For a closed convex subset $Q\subset X$, we call
a nonempty intersection
\[
 Q'=Q\cap B(p,r)\cap B(q,s)\qquad \text{with}\quad
 p,q\in Q \quad \text{and}\quad r+s\leq d(p,q)+1
\]
a {\em lens} in $Q$. Both distance functions $d_p$ and $d_q$
have oscillation at most one on $Q'$. Set $\Lens_0=\{X\}$ and
let $\Lens_{j+1}$ consist of all lenses in members of $\Lens_j$.
The assumption $\asrk(X)\leq k$ alone implies that the members
of $\Lens_k$ have uniformly bounded diameter. This is analogous
to the discreteness of fibers of $k$-strainer maps in spaces of
dimension $k$.

Our main geometric observation concerns the map $S_t^p$ which moves
points toward $p$ by distance $t$, stopping at $p$ if necessary.
For sufficiently large $t$, depending only on $D$, the restriction
of $S_t^p$ to a set of diameter at most $D$ factors through
a product $\R\times Q'$, where $Q'$ is a lens, by two
$1$-Lipschitz maps. Therefore, we can separate a radial coordinate
from the remaining geometry.

The main technical ingredient is a decomposition result
(Proposition~\ref{prop:decomposition}). For every $r>0$ there
exists $D<\infty$ such that every compactly supported integral
current $V$ admits a decomposition
\[
 V=W+\sum_i V_i
\]
with
\[
 M(W)\leq\tfrac12 M(V), \quad
 \diam\operatorname{spt}V_i\leq D, \quad \text{and}\quad \sum_i M(\partial V_i)
 \leq M(\partial V)+r^{-1}M(V).
\]
No bound on the growth of $D$ in terms of $r$ is required. The proof of this result relies on uniform packing bounds, which follow from properness and cocompactness.

Suppose first that $\asrk(X)=1$. Given an integral $1$-cycle $T$ and a filling $V$, we apply the decomposition result to $V$ and shorten all pieces toward a common point $p$. The shortened boundary of each piece $V_i$ factors through a product $\R\times Q_i$, where $Q_i$ has uniformly bounded diameter. In this product, projection onto the Euclidean factor annihilates the cycle. The resulting homotopy provides a filling, which we map back to $X$. Its mass is bounded by $BM(\partial V_i)$, with $B$ independent of $D$.

Choosing $r$ sufficiently large in terms of $B$, we replace the shortened pieces by these fillings. Together with the shortened remainder and the homotopy of $T$, they yield
\[ \operatorname{Fill}_X(T)
 \leq CM(T)+\tfrac34 M(V).
\]
Taking the infimum over $V$ and absorbing $\tfrac34\operatorname{Fill}_X(T)$ into the left-hand side gives $\operatorname{Fill}_X(T)\leq 4CM(T)$.

If $\asrk(X)=2$, the members of $\Lens_2$ have uniformly bounded diameter. Thus, the linear filling inequality for $2$-cycles in products $\R^2\times Q_2$, $Q_2\in \Lens_2$, follows directly by projection onto the Euclidean factor. The preceding argument, applied in the convex factor, then establishes the inequality in products $\R\times Q_1$, $Q_1\in \Lens_1$, and subsequently in $X$. The general proof proceeds by the same descending induction.

The uniform packing bounds used in the decomposition result are the only place where cocompactness enters the proof of the linear filling inequality in terms of the asymptotic rank.
\medskip

\noindent{\bf Funding.}  Partial support through the German Research Foundation grants FR 2664/3-1 and TRR 352-Project-ID 470903074, through the Studienstiftung des deutschen Volkes doctoral fellowship, and through the Fondation Sciences Math\'ematiques de Paris (FSMP) postdoctoral fellowship is acknowledged (J.W.P.).
\medskip

\noindent{\bf Use of AI.} 
In an earlier manuscript, the authors proved a filling inequality with a polylogarithmic loss. They developed the overall proof strategy and a metric differentiation argument for simplex boundaries.  Inspired by logarithmic partition bounds, they proposed a probabilistic approach to general cycles, which AI developed into a proof by random vertex relabeling.

The proof of the polylogarithmic filling bound and its improvement, the linear bound, rely on the first author's absorption argument \cite{Pet26} and uniform packing bounds. In the attempt to extend the Papasoglu--Swenson construction~\cite{PS26}, the authors proposed to allow exponentially growing multiplicities, exploiting the logarithmic dependence of the partition estimates on multiplicity.

Metric sparsification and slicing now replace the simplicial approximation used in \cite{LSU26, Pet26}. The authors' idea was to cut off a fixed fraction of the filling mass and shorten all pieces toward a common center, preserving cancellation of the newly created boundaries.

 GPT 6.3 Astra and earlier versions were used throughout the development of this paper as an auxiliary tool to explore and refine arguments, identify relevant literature, and assist in drafting and improving the exposition. The authors take full responsibility for the mathematical content and the final text.

\section{Preliminaries}\label{sec:prelim}

For background on Hadamard spaces we refer to \cite{BH99}. We denote by $B(x,r)$ the closed ball of radius $r$ about $x$ and by $xy$ the geodesic segment between $x$ and $y$. For a nonempty subset $A$ we write $d_A=d(\cdot,A)$, and for a point $p$ we set $d_p=d(p,\cdot)$. For nonempty sets $A,B$ we write $d(A,B)=\inf_{x\in A,y\in B}d(x,y)$. Nearest point projection onto a nonempty closed convex subset of a Hadamard space is $1$-Lipschitz. All products of metric spaces are equipped with the Euclidean product metric. For $z\in\R$ we set $z_+=\max\{z,0\}$.

We use the notation and terminology of \cite{AK00} for integral currents. For a current $V$ we write $\|V\|$, $M(V)$ and $\operatorname{spt}V$ for its mass measure, mass and support, respectively. If $T$ is a compactly supported integral $m$-cycle in a proper Hadamard space $P$, $m\geq1$, we set
\[
 \operatorname{Fill}_P(T)=\inf\{M(V): V\in\mathbf I_{m+1}(P),\ \partial V=T,\ \operatorname{spt}V\text{ compact}\}.
\]
This infimum is finite by coning. Let $P'$ be a proper Hadamard space and let $f_0,f_1\colon P\to P'$ be $1$-Lipschitz. If $d(f_0(x),f_1(x))\leq b$ for all $x\in\operatorname{spt}T$, then by the geodesic homotopy estimate \cite[Proposition 3.4 and Lemma 3.5]{BWY23},
\begin{equation}\label{eq:homotopy}
 \operatorname{Fill}_{P'}((f_1)_\#T-(f_0)_\#T)\leq (m+1)bM(T).
\end{equation}
In particular, coning implies that compactly supported integral $m$-cycles in $\R^j$ vanish for $1\leq m$ and $j\leq m$.

Unless stated otherwise, in Sections~\ref{sec:geometry}--\ref{sec:sparsification} we fix a proper cocompact Hadamard space $X$ and an integer $k\geq1$ with $\asrk(X)\leq k$. All constants may depend on $X$ and $k$. We fix a maximal $1$-separated subset $Z\subset X$. By properness and cocompactness, for every $r>0$ the cardinalities of $Z\cap B(x,r)$ are uniformly bounded in $x$.

\section{Radial projection and radial shortening}\label{sec:geometry}

In this section we establish the geometric factorization used in the proof of the linear filling inequality. We also prove a uniform diameter bound for the convex sets obtained by the successive intersections described in the introduction.

Let $Q\subset X$ be nonempty, closed and convex. For $p\in Q$ and $s,t\geq0$, denote by $\Pi_s^p$ the projection of $Q$ onto $Q\cap B(p,s)$ and by $S_t^p$ the map which moves each point of $Q$ toward $p$ by distance $t$, stopping at $p$ if necessary. Thus, $\Pi_s^p x$ lies on $px$ at distance $\min\{d_p(x),s\}$ from $p$. Consider the maps
\begin{align*}
 L_s^p\colon Q&\longrightarrow\R\times Q,&
 L_s^p(x)&=\big((d_p(x)-s)_+,\Pi_s^p x\big),\\
 U^p\colon\R\times Q&\longrightarrow Q,&
 U^p(z,x)&=\Pi_{z_+}^p x.
\end{align*}
\begin{lemma}
The maps $L_s^p$, $U^p$ and $S_t^p$ are $1$-Lipschitz.
\end{lemma}
\begin{proof}
Let $x'\in px$ and $y'\in py$ and put $u=d_p(x)$, $v=d_p(y)$, $u'=d_p(x')$ and $v'=d_p(y')$. Comparison with a Euclidean triangle gives
\begin{equation}\label{eq:radial-comparison}
 d(x',y')^2\leq (u'-v')^2+
 \frac{u'v'}{uv}\big(d(x,y)^2-(u-v)^2\big),
\end{equation}
where the second term is interpreted as zero if $uv=0$. In particular, the second term is bounded above by $d(x,y)^2-(u-v)^2$.
For $L_s^p$ the assertion follows since
\[
 \big|\min\{u,s\}-\min\{v,s\}\big|^2+
 \big|(u-s)_+-(v-s)_+\big|^2\leq |u-v|^2.
\]
For $U^p$, use
\[
 \big|\min\{u,z_+\}-\min\{v,w_+\}\big|
 \leq\max\{|u-v|,|z-w|\}.
\]
For $S_t^p$ it suffices to note that $u'=(u-t)_+$ is a $1$-Lipschitz function of $u$.
\end{proof}

We call a nonempty set of the form
\begin{equation}\label{eq:lens}
 Q'=Q\cap B(q,r)\cap B(p,s)\qquad \text{with} \quad r+s\leq d(p,q)+1,
\end{equation}
a \emph{lens in $Q$}, where $p,q\in Q$ and $r,s\geq0$. The triangle inequality gives
\[
 r-1\leq d_q(x)\leq r\qquad \text{and} \qquad s-1\leq d_p(x)\leq s
\] for $x\in Q'$. 
Therefore, a lens is a convex subset on which the distance to either center has oscillation at most one. In this sense a lens is a convex approximation to a fiber of a distance coordinate. Unlike in \cite{LN19}, no strainer condition on the centers is required.

Set $\Lens_0=\{X\}$. For $j\geq0$, let $\Lens_{j+1}$ consist of all lenses in members of $\Lens_j$. Thus, a member of $\Lens_j$ is a nonempty intersection of $2j$ balls obtained by $j$ successive applications of \eqref{eq:lens}, the centers of each pair of balls belonging to the intersection of the preceding pairs. All members of $\Lens_j$ are closed and convex.

\begin{lemma}\label{lem:projection-lens}
Let $Q\subset X$ be nonempty, closed and convex, $p\in Q$ and $E\subset Q$ nonempty and compact with $\diam E\leq D$, where $D\geq1$. Put $H=\max_{x\in E}d_p(x)$. If $D^2\leq t<H$, then $\Pi_{H-t}^p(E)$ is contained in a lens in $Q$.
\end{lemma}
\begin{proof}
Choose $q\in E$ with $d_p(q)=H$ and put $s=H-t$. For $y\in E$ we have $d_p(y)\geq H-D\geq s$. By \eqref{eq:radial-comparison}, we have
\[
 d(q,\Pi_s^p y)^2\leq t^2+d(q,y)^2\leq t^2+D^2\leq(t+1)^2.
\]
Hence, $\Pi_s^p(E)$ is contained in the lens $Q\cap B(q,t+1)\cap B(p,s)$.
\end{proof}

\begin{lemma}\label{lem:factorization}
Under the assumptions of Lemma~\ref{lem:projection-lens} there is a lens $Q'$ in $Q$ and there are $1$-Lipschitz maps
\[
 Q\xrightarrow{\ \Phi\ }\R\times Q'\xrightarrow{\ \Psi\ }Q,
 \qquad \text{with}\quad \Psi\circ\Phi=S_t^p\quad\text{on }E.
\]
\end{lemma}
\begin{proof}
Put $s=H-t$ and let $Q'$ be the lens from Lemma~\ref{lem:projection-lens}. Let $\Phi$ be the composition of $L_s^p$ with nearest point projection onto $\R\times Q'$ and set $\Psi(z,w)=U^p(z+s-t,w)$. Both maps are $1$-Lipschitz. For $y\in E$ we have
\[  \Phi(y)=(d_p(y)-s,\Pi_s^p y)\qquad\text{and}\qquad \Psi(\Phi(y))=\Pi_{(d_p(y)-t)_+}^p(\Pi_s^p y). \]
Since $(d_p(y)-t)_+\leq s\leq d_p(y)$, the last expression equals $S_t^p y$.
\end{proof}

\begin{lemma}\label{lem:bounded-lenses}
Let $X$ be a Hadamard space, not necessarily proper or cocompact. If $\asrk(X)\leq k$, there exists $\Delta<\infty$ such that $\diam Q\leq\Delta$ for every $Q\in\Lens_k$.
\end{lemma}
\begin{proof}
We first consider a lens $Q'$ in $Q$ as in \eqref{eq:lens} with $r,s\geq R>0$. Define $1$-Lipschitz maps
\[
 P\colon [0,R]\times Q'\longrightarrow Q\qquad
 \text{and}\qquad J\colon Q\longrightarrow [0,R]\times Q'
\]
by $P(t,x)=U^q(r-t,x)$ and by composing $L_s^p$ with nearest point projection onto $[0,R]\times Q'$ to obtain $J$. For $x\in Q'$ and $t\in[0,R]$ put $y=P(t,x)$ and $(u,z)=J(y)$. Since $J(x)=(0,x)$ and $d(x,y)\leq t$, we obtain
\[
 u^2+d(z,x)^2\leq t^2.
\]
On the other hand, $d(q,y)\leq r-t$ and $d(q,p)\geq r+s-1$. Hence, $d(p,y)\geq s+t-1$ and $u\geq t-1$. In particular,
\[
 d(J(P(t,x)),(t,x))^2\leq 2t(t-u)\leq 2R.
\]

Consider now a sequence of inclusions $Q_i'\subset Q_i$ as above, with $R=R_i\to\infty$, and choose $x_i\in Q_i'$. Fix a nonprincipal ultrafilter $\omega$ on $\mathbb N$. Denote by $Q_\omega'$ and $Q_\omega$ the ultralimits of $Q_i'$ and $Q_i$ with basepoints $x_i$ and rescaled metrics $R_i^{-1}d$. Since $P_i(0,x_i)=x_i$ and $J_i(x_i)=(0,x_i)$, these maps induce $1$-Lipschitz maps
\[
 [0,1]\times Q_\omega'\xrightarrow{\ P_\omega\ }Q_\omega
 \xrightarrow{\ J_\omega\ }[0,1]\times Q_\omega'.
\]
The preceding estimate implies $J_\omega\circ P_\omega=\operatorname{id}$. Therefore, $P_\omega$ is an isometric embedding.

Suppose for contradiction that there exist sequences
\[
 X=Q_{0,i}\supset Q_{1,i}\supset\cdots\supset Q_{k,i},
\]
where each $Q_{j+1,i}$ is a lens in $Q_{j,i}$ and $Q_{k,i}$ contains a geodesic segment of length $2R_i$ with $R_i\to\infty$. Let $x_i\in Q_{k,i}$ be one endpoint of this segment. Both radii in every intersection are at least $R_i$. After rescaling by $R_i^{-1}$ and taking ultralimits with basepoints $x_i$, the preceding argument gives isometric embeddings of $[0,1]\times Q_{j+1,\omega}$ into $Q_{j,\omega}$ for $0\leq j<k$. As $Q_{k,\omega}$ contains a unit segment, iterating the embeddings yields an isometric embedding of $[0,1]^{k+1}$ into an asymptotic cone of $X$. This contradicts $\asrk(X)\leq k$.
\end{proof}

\section{Linear filling inequalities}\label{sec:filling}

We first state the metric sparsification property and derive a decomposition result for integral currents. The latter, together with the factorization of radial shortening, will be used to prove Theorem~\ref{thm:linear-filling}.

\subsection{Decomposition of currents}

The following finite version of metric sparsification \cite{CTWY08} is a crucial technical ingredient. It states that one can retain at least half the mass of a measure in uniformly bounded sets separated by any prescribed distance. We defer its proof to Section~\ref{sec:sparsification}.

\begin{proposition}\label{lem:sparsification}
For every $\rho>0$ there is an $L<\infty$ such that, for every finite subset $F\subset Z$ and every probability measure $\mu$ on $F$, there are nonempty subsets $A_1,\ldots,A_l$ of $F$ with
\[
 \mu\Big(\bigcup_i A_i\Big)\geq\tfrac12,\qquad
 \diam A_i\leq L,\qquad \text{and}\qquad d(A_i,A_{i'})>\rho 
\] for $i\neq i'$.
\end{proposition}

\begin{proposition}\label{prop:decomposition}
For every $r>0$ there is a constant $D\geq 1$ with the following property. Let $0\leq j\leq k$, $Q\in\Lens_j$, $P=\R^j\times Q$ and let $\pi\colon P\to Q$ denote the projection. Every compactly supported $V\in\mathbf I_m(P)$, $m\geq 1$, admits a finite decomposition into compactly supported integral currents
\[
 V=W+\sum_i V_i\qquad \text{with}\quad M(V)=M(W)+\sum_i M(V_i),
\]
such that
\begin{align*}
 M(W)&\leq\tfrac12 M(V),\\
 \diam\pi(\operatorname{spt} V_i)&\leq D,\\
 \sum_i M(\partial V_i)&\leq M(\partial V)+r^{-1}M(V).
\end{align*}
\end{proposition}

\begin{proof}[Proof of Proposition~\ref{prop:decomposition}]
Set $\rho=2(1+r)$ and let $L$ be given by Proposition~\ref{lem:sparsification}. We may assume $M(V)>0$. The closed unit neighborhood of $\pi(\operatorname{spt}V)$ meets $Z$ in a finite set. Order this set and define $\sigma(x)$ for $x\in\pi(\operatorname{spt}V)$ to be its first point at distance at most one from $x$. This gives a Borel map with finite image $F\subset Z$. Apply Proposition~\ref{lem:sparsification} to the probability measure $\mu=(\sigma\circ\pi)_\#(\|V\|/M(V))$ on $F$.

For the resulting sets $A_i$, define $g_i(p)=d(\pi p,A_i)$ on $P$. The union of the sublevel sets $\{g_i\leq 1\}$ carries at least half the mass of $V$, and the sets $\{g_i\leq 1+r\}$ are pairwise disjoint. Since each $g_i$ is $1$-Lipschitz, the slicing theorem \cite[Theorems 5.6 and 5.7]{AK00} gives
\[
 \int_1^{1+r} \sum_i M(\langle V,g_i,u\rangle) \,du
 \leq\sum_i\|V\|(\{1<g_i<1+r\})\leq M(V).
\]
Hence, there is a common level $u\in(1,1+r)$ at which the restrictions and slices are integral and the sum of slice masses is at most $M(V)/r$.

Set $V_i=V\llcorner\{g_i\leq u\}$ and $W=V-\sum_i V_i$. These currents are compactly supported. Since the sublevel sets are pairwise disjoint, $W$ is the restriction to their complement, so the decomposition is mass additive and $M(W)\leq M(V)/2$. Moreover, $\pi(\operatorname{spt}V_i)$ has diameter at most $D=L+2(1+r)$. Finally, the slicing identity
\[ \partial V_i=(\partial V)\llcorner \{g_i\leq u\}+\langle V,g_i,u\rangle \]
and the disjointness of the sublevel sets give
\[ \sum_i M(\partial V_i)\leq M(\partial V)+M(V)/r, \]which proves the claim.
\end{proof}

\subsection{Proof of the main theorem}

We prove the linear inequality simultaneously for the products of members of $\Lens_j$ with $\R^j$, by descending induction on $j$.

\begin{proof}[Proof of Theorem~\ref{thm:linear-filling}]
By \cite[Theorem C]{Kle99}, if $\asrk(X)>k$ then $X$ contains a $(k+1)$-flat, and nearest point projection onto this flat shows that Euclidean spheres of radius $R$ in the flat have filling mass equal to $R/(k+1)$ times their mass, contradicting (ii) as $R\to\infty$.

Assume henceforth that $\asrk(X)\leq k$. Suppose every compactly supported $k$-cycle in $X$ admits a compactly supported filling of mass at most $K$ times its mass. Let $T$ be an integral $k$-cycle in $X$ of arbitrary support. Assume $T\neq 0$ and choose projections onto increasing closed balls about a fixed point so that the resulting compactly supported cycles~$T_i$ satisfy $M(T_i-T)\leq 2^{-i-2}M(T)$ for $i\geq 1$. Such projections exist since the mass of the difference is bounded by twice the mass of $T$ outside the ball. Putting $T_0=0$ we have
\[
 \sum_{i=1}^{\infty}M(T_i-T_{i-1})\leq 2M(T).
\]
Choose compactly supported fillings $V_i$ of $T_i-T_{i-1}$ with $M(V_i)\leq KM(T_i-T_{i-1})$. The series $\sum_i V_i$ converges in the normal mass norm by completeness of the space of normal currents. The limit $V$ is integral by the closure theorem \cite[Section 3 and Theorem 8.5]{AK00}. Its boundary is $T$ and $M(V)\leq 2KM(T)$. It therefore suffices to establish the inequality for compactly supported cycles with compactly supported fillings.

We now prove by descending induction on $j$ that there is a constant $C^{(j)}$ such that for every $Q\in\Lens_j$ and every compactly supported integral $k$-cycle $T$ in $P=\R^j\times Q$,
\begin{equation}\label{eq:inductive-fill} \operatorname{Fill}_P(T)\leq C^{(j)}M(T).
\end{equation}
For $j=k$, fix $p\in Q$. By Lemma~\ref{lem:bounded-lenses}, the projection onto $\R^k\times\{p\}$ moves points by at most $\Delta$. The projected cycle is zero, so \eqref{eq:homotopy} gives \eqref{eq:inductive-fill} with $C^{(k)}=(k+1)\Delta$.

Suppose $j<k$ and that \eqref{eq:inductive-fill} holds for $j+1$. Fix $Q\in\Lens_j$ and $p\in Q$, and let $\pi\colon P\to Q$ denote projection. Put $B=\max\{1,C^{(j+1)}\}$ and $F_t=\operatorname{id}_{\R^j}\times S_t^p$. We first observe that if $U$ is a compactly supported integral $k$-cycle in $P$ with $\diam\pi(\operatorname{spt}U)\leq D$, where $D\geq 1$, then
\begin{equation}\label{eq:shortened-fill}
 \operatorname{Fill}_P((F_t)_\# U) \leq BM(U),\qquad t=D^2.
\end{equation}
We may assume $U\neq 0$. If $\pi(\operatorname{spt}U)\subset B(p,t)$, the shortened cycle lies in $\R^j\times\{p\}$ and hence vanishes. Otherwise Lemma~\ref{lem:factorization}, applied to $E=\pi(\operatorname{spt}U)$, gives $1$-Lipschitz maps
\[ P\xrightarrow{\ \widehat\Phi\ }\R^{j+1}\times Q'  \xrightarrow{\ \widehat\Psi\ }P
\] with $ Q'\in\Lens_{j+1}$ by taking products with the identity on $\R^j$. Their composition agrees with $F_t$ on $\operatorname{spt}U$. Filling $\widehat\Phi_\#U$ using the induction hypothesis and pushing the fillings forward by $\widehat\Psi$ proves \eqref{eq:shortened-fill}. The constant $B$ is independent of $D$.

We now apply the absorption argument of \cite{Pet26}. Choose $r=4B$ and let $D$ be the constant from Proposition~\ref{prop:decomposition} for this $r$. Set $t=D^2$. Given a compactly supported $k$-cycle $T$ in $P$, take any compactly supported integral filling $V$ of $T$. By Proposition~\ref{prop:decomposition} we can write $V=W+\sum_i V_i$ with
\[
 M(W)\leq\tfrac12 M(V),\quad \diam \pi(\operatorname{spt} V_i) \leq D,\quad\text{and}\quad
 \sum_i M(\partial V_i)\leq M(T)+r^{-1}M(V).
\]
Since the same shortening is applied to all the pieces, we have
\[
 (F_t)_\#T=\partial (F_t)_\#W+\sum_i (F_t)_\#\partial V_i.
\]
Adding fillings of $(F_t)_\#\partial V_i$ to $(F_t)_\#W$ yields a filling of $(F_t)_\#T$. By \eqref{eq:homotopy}, the cycle $T-(F_t)_\#T$ has filling mass at most $(k+1)tM(T)$. Together with \eqref{eq:shortened-fill}, this gives
\begin{align*}
 \operatorname{Fill}_P(T)
 &\leq (k+1)tM(T)+M(W)+B\sum_i M(\partial V_i)\\
 &\leq \big((k+1)t+B\big)M(T)+\left(\tfrac12+\tfrac Br\right)M(V)\\
 &=\big((k+1)t+B\big)M(T)+\tfrac34 M(V).
\end{align*}
Taking the infimum over $V$ and subtracting $\tfrac34\operatorname{Fill}_P(T)$ gives \eqref{eq:inductive-fill} with $C^{(j)}=4((k+1)t+B)$. For $j=0$ this gives the required inequality with compactly supported fillings (enlarging the constant to $C^{(0)}+1$).
\end{proof}

\begin{proof}[Proof of Corollary~\ref{cor:lipschitz-filling}]
Let $[\beta]$ be the integral current induced by the Lipschitz cycle $\beta$. By \cite[Corollary 1.3]{Sta26b}, the infimum on the left equals the infimum of the masses of integral currents with boundary $[\beta]$. The assertion follows from Theorem~\ref{thm:linear-filling} and $M([\beta])\leq\operatorname{Vol}(\beta)$.
\end{proof}

\begin{proof}[Proof of Corollary~\ref{cor:homotopical}]
For $k\geq2$, a Lipschitz triangulation of $S^k$ gives an integral Lipschitz cycle induced by $f$ of volume $\operatorname{Vol}(f)$. By Corollary~\ref{cor:lipschitz-filling} and \cite[Theorem 1.4]{VW26}, the infimal volume of Lipschitz extensions is at most $C_k\operatorname{Vol}(f)$. If $\operatorname{Vol}(f)>0$, enlarge the constant to obtain an extension satisfying the asserted inequality. If $\operatorname{Vol}(f)=0$, use the Euclidean inequality in \cite[Theorem 1.2]{VW26}. For $k=1$, the assertion is the classical linear homotopical isoperimetric inequality in Gromov hyperbolic CAT(0) spaces (cf.~\cite{Wen08}).
\end{proof}

\section{Metric sparsification}\label{sec:sparsification}

To prove Proposition~\ref{lem:sparsification}, it suffices to find, for every probability measure on a finite subset $F\subset Z$, a set $A\subset F$ of positive measure and uniformly bounded diameter such that $\mu(N_\rho(A))\leq2\mu(A)$, where neighborhoods are taken in $F$. One can then remove $N_\rho(A)$ and apply the same assertion to the remaining measure. We obtain such sets from partitions of unity with bounded mesh and small variation. The construction of the partitions is independent of the measure.

We first establish the metric covering estimates used in the proof. Then we give a refinement inequality which permits their repeated application. Only in the subsequent radial projection argument do we use the CAT(0) condition and the bounds on iterated lenses.

\subsection{Partitions subordinate to coverings}

A \emph{partition of unity} on a nonempty finite metric space $Y$ is a finite family of functions $f_i\colon Y\to[0,1]$, $i\in I$, with $\sum_{i\in I}f_i=1$. It is convenient to consider the map $v\colon Y\to\R^I$ given by $v_i=\sqrt{f_i}$. Its coordinates are nonnegative and $|v(x)|=1$ for every $x\in Y$, where $|\cdot|$ denotes the Euclidean norm. Conversely, every such map defines a partition of unity by $f_i=v_i^2$. Below we call $v$ a \emph{partition} on $Y$ and set $Y_i=\{x\in Y:v_i(x)>0\}$, omitting empty sets. The \emph{mesh} of $v$ is $\operatorname{mesh}(v)=\max_i\diam Y_i$. For a map $g$ on $Y$ with values in a metric space, the \emph{mesh with respect to $g$} is $\max_i\diam g(Y_i)$.

We use a form of the power construction due to Johnson, Lindenstrauss and Schechtman \cite{JLS86}; see also \cite[Lemma 3.2]{Bas24}. The logarithmic dependence on the multiplicity is essential below, since the covering multiplicities may grow exponentially in the radii of balls.

\begin{lemma}\label{lem:cover-partition}
Let $Y$ be a nonempty finite metric space covered by finitely many sets $U_i$, with multiplicity at most $N$. Suppose that for every $x\in Y$ there is an $i$ with $B(x,L)\subset U_i$, where $L>0$. Then there is a partition $v$ on $Y$ with $Y_i\subset U_i$ and
\[
 \operatorname{Lip}(v)\leq C\frac{\log(2N)}{L}
\]
for a universal constant $C$.
\end{lemma}
\begin{proof}
Set $\phi_i(x)=\min\{1,L^{-1}d(x,Y\setminus U_i)\}$, with $\phi_i=1$ if $U_i=Y$. Then $\max_i\phi_i(x)=1$, each coordinate is $L^{-1}$-Lipschitz, and at most $N$ coordinates are positive at each point. Let $p=\lceil\log(2N)\rceil$ and set $v(x)=\phi(x)^p/|\phi(x)^p|$, with coordinatewise powers. For $a=\phi(x)$, $b=\phi(y)$ and $H=\max\{\|a\|_{2p},\|b\|_{2p}\}\geq1$, factoring the difference of the powers and applying H\"older's inequality gives
\[
 |a^p-b^p|\leq pH^{p-1}\|a-b\|_{2p}
 \leq pH^{p-1}(2N)^{1/(2p)}L^{-1}d(x,y).
\]
Normalizing the vectors gives $|v(x)-v(y)|\leq2H^{-p}|a^p-b^p|$. Since $(2N)^{1/(2p)}\leq\sqrt e$, the result follows.
\end{proof}

\subsection{Partitions for coarsely contracting maps}

The next two lemmas use only that the ambient space is geodesic and has uniformly bounded packing numbers on a maximal $1$-separated set $Z$ as in Section~\ref{sec:prelim}.

\begin{lemma}\label{lem:packing}
There exists a constant $C_X$ such that for every $x\in X$ and $s\geq0$,
\begin{equation}\label{eq:packing}
 \#(Z\cap B(x,s))\leq\exp(C_X(s+1)).
\end{equation}
\end{lemma}
\begin{proof}
Subdivide a geodesic from $x$ to a point of $Z\cap B(x,s)$ into at most $\lceil s\rceil$ segments of length at most one and replace the subdivision points by points of $Z$ within distance one, using a fixed initial point and keeping the endpoint. Consecutive points are at distance at most three. The uniform bound on the number of such neighbors gives \eqref{eq:packing}.
\end{proof}

\begin{lemma}\label{lem:coarse-partition}
There is a constant $C_0$ depending only on $X$ such that the following holds. Let $Y\subset X$ be finite and nonempty and suppose $g\colon Y\to X$ satisfies
\[
 d(g(x),g(y))\leq D+\lambda d(x,y),\qquad x,y\in Y.
\]
for some $D\geq 0$ and $\lambda>0$. Then there is a partition $v$ on $Y$ with
\[
 \operatorname{Lip}(v)^2\leq C_0\lambda^2
 \qquad \text{and}\qquad \diam g(Y_i)\leq 4(D+1).
\]
\end{lemma}

\begin{proof}
Replace each $g(x)$ by a point of $Z$ within distance one, and denote the nonempty fibers of the resulting map by $U_z$. Set $L=(D+1)/\lambda$ and $A_z=\{x\in Y:d(x,U_z)\leq L\}$. Every point belongs to a fiber $U_z$, so its closed $L$-ball in $Y$ is contained in $A_z$. If $x\in A_z$, then $d(g(x),z)\leq D+\lambda L+1=2(D+1)$. Hence, $\diam g(A_z)\leq4(D+1)$ and the multiplicity $N$ of the covering by the $A_z$ satisfies $\log(2N)\leq C(D+1)$ by \eqref{eq:packing}. Applying Lemma~\ref{lem:cover-partition} gives the desired partition, since $\log(2N)/L\leq C\lambda$.
\end{proof}

\subsection{Refinements and diameter reduction}

The preceding lemma gives partitions whose Lipschitz constants are proportional to the contraction coefficient $\lambda$, independently of the additive error. In the radial projection argument below, a change of projection radius by $h$ on a set of diameter $D$ will give $\lambda$ of order $h/D$. There are of order $D/h$ successive refinements. Adding their Lipschitz constants would not yield a bound tending to zero with $h/D$. The square-root representation of partitions instead gives an estimate for the sum of their squared Lipschitz constants, of order $(D/h)(h/D)^2=h/D$.

\begin{lemma}\label{lem:refinement}
Let $v$ be a partition on a nonempty finite metric space $Y$. For each $i\in I$, let $w^i\colon Y_i\to\R^{J_i}$ be a partition. Define $v*w$ by the coordinates $(v*w)_{i,l}(x)=v_i(x)w^i_l(x)$ for $x\in Y_i$, extended by zero on $Y\setminus Y_i$, where $l\in J_i$. Then $v*w$ is a partition and
\begin{equation}\label{eq:refinement}
 \operatorname{Lip}(v*w)^2\leq \operatorname{Lip}(v)^2+\max_i\operatorname{Lip}(w^i)^2.
\end{equation}
\end{lemma}
\begin{proof}
The identity $\sum_{i,l}(v*w)_{i,l}^2=\sum_i v_i^2=1$ proves the first assertion. For unit vectors $\xi,\zeta$ and nonnegative numbers $a,b$,
\[
 |a\xi-b\zeta|^2=(a-b)^2+ab|\xi-\zeta|^2.
\]
Apply this identity to each block of $v*w$ at $x,y\in Y$. When one of the block coefficients vanishes, only the first term remains. Summing and using $\sum_i v_i(x)v_i(y)\leq1$ gives \eqref{eq:refinement}; cf.~\cite{DG07}.
\end{proof}

We call the partition $v*w$ a \emph{refinement} of $v$. Each of its coordinate supports is contained in the corresponding $Y_i$. We also call a partition obtained by finitely many such operations a refinement of $v$.

The following observation reduces the construction of partitions of a prescribed mesh to a diameter estimate.

\begin{lemma}\label{lem:diameter-iteration}
Let $Q$ be a metric space. Suppose there exist $C,\alpha,D_0>0$ such that for every $D\geq D_0$ and every nonempty finite subset $Y\subset Q$ with $\diam Y\leq D$ there is a partition of mesh at most $D/2$ and squared Lipschitz constant at most $CD^{-\alpha}$. Then for every $s\geq D_0$ and every nonempty finite subset $Y\subset Q$ there is a partition $v$ with
\[
 \operatorname{mesh}(v)\leq s\qquad \text{and}\qquad\operatorname{Lip}(v)^2\leq\frac{C}{2^\alpha-1}s^{-\alpha}.
\]
\end{lemma}
\begin{proof}
Choose $N\geq0$ such that $\diam Y\leq 2^Ns$. Starting with the constant partition on $Y$, use the assumption to refine the partition at the scales $2^Ns,2^{N-1}s,\ldots,2s$, in this order. The resulting partition has mesh at most $s$ and, by \eqref{eq:refinement},
\[
 \operatorname{Lip}(v)^2\leq C\sum_{\ell=1}^N(2^\ell s)^{-\alpha}
 \leq\frac{C}{2^\alpha-1}s^{-\alpha},
\] which proves the claim.
\end{proof}

\subsection{Partitions and radial projection}

Let $Q\subset X$ be nonempty, closed and convex, $p\in Q$ and $Y\subset Q$ finite and nonempty. For $u\geq0$ we set $P_u=\Pi_u^p$. The next lemma increases the radius of projection from $u$ to $u+h$ without increasing the prescribed upper bound on the projected mesh. We first use convexity to construct a partition with controlled mesh at radius $u+2h$. Projecting its sets back to radius $u+h$ puts them in lenses, where a further refinement is available by the induction hypothesis. The two refinements are estimated separately by~\eqref{eq:refinement}.

\begin{lemma}\label{lem:radial-extension}
Suppose that for some $b\geq1$ and $\varepsilon>0$, every nonempty finite subset of any lens in $Q$ admits a partition of mesh at most $b$ and squared Lipschitz constant at most $\varepsilon$. Suppose moreover that $d_p(x)\geq R$ for all $x\in Y$. Let $u\geq0$ and $h>0$ satisfy
\[
 u+2h\leq R\qquad \text{and}\qquad h\geq[4(b+1)]^2.
\]
Then every partition $v$ on $Y$ of mesh at most $b$ with respect to $P_u$ admits a refinement $\tilde v$ of mesh at most $b$ with respect to $P_{u+h}$ and
\[
 \operatorname{Lip}(\tilde v)^2\leq\operatorname{Lip}(v)^2
 +4C_0\left(\frac{h}{R-u}\right)^2+\varepsilon,
\]
where $C_0$ is the constant in Lemma~\ref{lem:coarse-partition}.
\end{lemma}
\begin{proof}
For $x,y\in Y_i=\{v_i>0\}$ the function $w\mapsto d(P_wx,P_wy)$ is convex on $[0,R]$. Since $\diam P_u(Y_i)\leq b$ and $P_R$ is $1$-Lipschitz, we obtain
\[
 d(P_{u+2h}x,P_{u+2h}y)\leq b+\frac{2h}{R-u}d(x,y).
\]
Apply Lemma~\ref{lem:coarse-partition} to $P_{u+2h}$ on $Y_i$ and refine $v$. By \eqref{eq:refinement}, the squared Lipschitz constant increases by at most $4C_0(h/(R-u))^2$. Every set $U$ associated with a coordinate of the refined partition satisfies
\[
 \diam P_{u+2h}(U)\leq4(b+1).
\]

All points of $P_{u+2h}(U)$ are at distance $u+2h$ from $p$. Since $h\geq[4(b+1)]^2$ and $h<u+2h$, Lemma~\ref{lem:projection-lens} implies that $P_{u+h}(U)$ is contained in a lens in $Q$. By assumption there is a partition on $P_{u+h}(U)$ of mesh at most $b$ and squared Lipschitz constant at most $\varepsilon$. Pull it back to $U$ by $P_{u+h}$ and refine once more. Since $P_{u+h}$ is $1$-Lipschitz, the squared Lipschitz constant increases by at most $\varepsilon$. This yields the required refinement.
\end{proof}

\subsection{Partitions of prescribed mesh}

\begin{proposition}\label{lem:small-variation}
For every $0\leq j\leq k$ there exist constants $K_j>0$, $s_j\geq1$ and $0<\alpha_j\leq1$ such that for every $Q\in\Lens_j$, every nonempty finite subset $Y\subset Q$ and every $s\geq s_j$ there is a partition $v$ on $Y$ with
\[
 \operatorname{mesh}(v)\leq s\qquad \text{and}\qquad \operatorname{Lip}(v)^2\leq K_js^{-\alpha_j}.
\]
\end{proposition}
\begin{proof}
We argue by descending induction on $j$. For $j=k$, the constant partition suffices by Lemma~\ref{lem:bounded-lenses}. Suppose that the assertion holds for $j+1$, with constants $C=K_{j+1}$ and $\alpha=\alpha_{j+1}$. In view of Lemma~\ref{lem:diameter-iteration}, it suffices to prove the following assertion: for all sufficiently large $D$, every $Q\in\Lens_j$ and every nonempty finite subset $Y\subset Q$ of diameter at most $D$ admits a partition of mesh at most $D/2$ and squared Lipschitz constant at most $C'D^{-\alpha/8}$, where $C'$ is uniform in $Q$ and $Y$.

Fix $D,Y,Q$ as above, choose $p\in Y$ and put $s=D/32$. In particular, $d_p(x)\leq D$ on $Y$. We first partition $Y$ using the distance to $p$. For integers $\ell\geq0$ put
\[
 \phi_\ell(x)=\big(1-|d_p(x)/s-\ell|\big)_+.
\]
Omit identically zero coordinates. There are at most two positive coordinates at any point, their sum is one and hence $|\phi(x)|\geq1/\sqrt{2}$. Each coordinate is $s^{-1}$-Lipschitz and the difference $\phi(x)-\phi(y)$ has at most four nonzero coordinates. Hence, normalizing $\phi$ gives a partition with squared Lipschitz constant at most $32/s^2$. Each nonempty set $U=\{\phi_\ell>0\}$ satisfies
\[
 R\leq d_p(x)\leq R+2s\qquad \text{and}\qquad  R=(\ell-1)_+s\leq D 
\]with $x\in U$.

We construct a partition on $U$ of mesh at most $b$ with respect to $P_{(R-s)_+}$. We choose parameters $b,h>0$ satisfying
\begin{equation}\label{eq:diam-scales}
 b\geq s_{j+1},\qquad [4(b+1)]^2\leq h,\qquad 2h\leq s,\qquad \text{and}\qquad  b\leq D/4.
\end{equation}
These parameters will be independent of $U$. If $R\leq s$, the constant partition has the required property. Suppose $R>s$. Starting with the constant partition at radius zero, apply Lemma~\ref{lem:radial-extension} at the radii
\[
 u=0,h,2h,\ldots,(N-1)h
 \qquad \text{with}\quad N=\left\lceil\frac{R-s}{h}\right\rceil.
\]
At every step, $u<R-s$ and hence $R-u\geq s$ and $u+2h\leq R$. We apply the lemma with $\varepsilon=Cb^{-\alpha}$, using the induction hypothesis for the lenses in $Q$. After $N$ steps we obtain a partition of mesh at most $b$ with respect to $P_{Nh}$. Since $Nh\geq R-s$, its mesh with respect to $P_{R-s}$ is also at most $b$. Indeed, $P_{R-s}=P_{R-s}\circ P_{Nh}$ and $P_{R-s}$ is $1$-Lipschitz.

The squared Lipschitz constant of this partition is bounded by
\[
 N\big(4C_0(h/s)^2+Cb^{-\alpha}\big)
 \leq C_1\left(\frac hD+\frac Dh b^{-\alpha}\right),
\]
where we used $N\leq D/h+1\leq2D/h$ and $s=D/32$. The same bound holds when $R\leq s$. Since projection onto the ball of radius $(R-s)_+$ moves each point of $U$ by at most $3s$, the partition on $U$ has mesh at most $6s+b$ with respect to the original metric.

Refine the initial partition on $Y$ by these partitions on its sets $U$. The mesh of the resulting partition is at most $6s+b\leq D/2$ by \eqref{eq:diam-scales}, and its squared Lipschitz constant is bounded by
\[
 C_2\left(D^{-2}+\frac hD+\frac Dh b^{-\alpha}\right).
\]
Choose $b=D^{1/4}$ and $h=Db^{-\alpha/2}$. Since $0<\alpha\leq1$, the inequalities in \eqref{eq:diam-scales} hold for all sufficiently large $D$, with a threshold independent of $Q$ and $Y$. With this choice the last expression is bounded by $C'D^{-\alpha/8}$ for a uniform constant $C'$. The assertion follows and Lemma~\ref{lem:diameter-iteration} completes the induction.
\end{proof}

\subsection{Separated sets and Property A}

\begin{proof}[Proof of Proposition~\ref{lem:sparsification}]
We adapt the argument of \cite[Proposition 3.2 and Theorem 3.8]{BNSWW13}. Let $N$ be a uniform bound on $\#(Z\cap B(x,\rho))$. Choose $L\geq s_0$ such that $2\rho\sqrt{K_0L^{-\alpha_0}}\leq 1/N$, where $K_0$ and $\alpha_0$ denote the constants for $j=0$ in Proposition~\ref{lem:small-variation}. By that proposition there is a partition $v$ on $F$ with mesh at most $L$ and, writing $p_i=v_i^2$,
\[
 \sum_i |p_i(x)-p_i(y)|\leq 2|v(x)-v(y)|\leq 1/N
 \qquad\text{if} \quad d(x,y)\leq\rho.
\]
Consequently, for each $x\in F$,
\[
 \sum_i\max_{y\in F\cap B(x,\rho)}p_i(y)
 \leq 1+\sum_{y\in F\cap B(x,\rho)}\sum_i|p_i(y)-p_i(x)|\leq 2.
\]
For $0\leq u\leq 1$, set $E_{i,u}=\{y\in F:p_i(y)>u\}$, and denote by $N_\rho(E)$ the closed $\rho$-neighborhood of $E$ in $F$. Integrating the preceding inequality and using $\sum_i p_i=1$ gives
\[ \sum_i \int_0^1\mu(N_\rho(E_{i,u}))\,du\leq 2\qquad \text{and} \qquad \sum_i\int_0^1\mu(E_{i,u})\,du=1.
\]
Thus, there is a set $E=E_{i,u}$ with positive mass, diameter at most $L$, and $\mu(N_\rho(E))\leq 2\mu(E)$.

Set $A_1=E$ and apply the same argument to the restriction of $\mu$ to $F\setminus N_\rho(A_1)$, normalized to have mass one, if that restriction is nonzero. Continue, taking neighborhoods relative to the remaining subset. The sets $A_i$ obtained in this way have pairwise distance greater than $\rho$. At each step the removed neighborhood has mass at most $2\mu(A_i)$. Since their union has full measure, $\sum_i\mu(A_i)\geq1/2$.
\end{proof}

\begin{proof}[Proof of Corollary~\ref{cor:property-a}]
First note that any proper cocompact Hadamard space $X$ has finite flat rank. Indeed, the uniform packing bound for unit balls excludes flats of arbitrarily large dimension. By \cite[Theorem C]{Kle99}, we can thus choose a finite $k\geq 1$ with $\asrk(X)\leq k$.

We show that the net $Z$ has Property A. Given $R,\varepsilon>0$, choose $S\geq s_0$ with
\[
 2R\sqrt{K_0S^{-\alpha_0}}<\varepsilon.
\]
For each nonempty finite subset $Y\subset Z$, let $v$ be a partition given by Proposition~\ref{lem:small-variation} for $j=0$ and $s=S$. Choose $z_i\in Y_i$ and put
\[
 \mu_x=\sum_i v_i(x)^2\delta_{z_i}\qquad, \qquad x\in Y.
\] 
These are probability measures on $Z$ with $\operatorname{spt}\mu_x\subset B(x,S)\cap Z$. By Cauchy--Schwarz,
\[  \|\mu_x-\mu_y\|_1\leq\sum_i|v_i(x)^2-v_i(y)^2| \leq 2|v(x)-v(y)|\leq 2\sqrt{K_0S^{-\alpha_0}}\,d(x,y). \]
Exhaust $Z$ by finite subsets. Since each $B(x,S)\cap Z$ is finite, a diagonal subsequence gives probability measures $\mu_x$ for all $x\in Z$ with the same support and variation bounds. In particular, $\|\mu_x-\mu_y\|_1<\varepsilon$ whenever $d(x,y)\leq R$. This is the usual criterion for Property A; see, e.g., \cite[Section 2.2]{BCGO26}.

Every CAT(0) group is quasi-isometric to a net in a proper cocompact Hadamard space by the Milnor--\v{S}varc lemma. The assertion follows by quasi-isometry invariance of Property A and its equivalence with exactness for discrete groups (cf.~\cite[Introduction]{BCGO26}).
\end{proof}

\end{document}